\documentclass[fleqn,preprint,3p,a4paper]{elsarticle}

\usepackage{amssymb,mathrsfs,latexsym,amsfonts}
\usepackage{amsmath}
\usepackage{amsthm}
\usepackage{dcolumn}
\usepackage{endnotes}
\usepackage{tabularx}
\usepackage[matrix,arrow]{xy}
\usepackage{wasysym}

\newtheorem{theorem}{Theorem}[section]
\newtheorem{proposition}[theorem]{Proposition}
\newtheorem{lemma}[theorem]{Lemma}
\newtheorem{corollary}[theorem]{Corollary}

\theoremstyle{definition}
\newtheorem{definition}[theorem]{Definition}

\newtheorem{remark}[theorem]{Remark}
\newtheorem{question}[theorem]{Question}

\newcommand{\N}{\mathbb N}
\newcommand{\R}{\mathbb R}
\newcommand{\K}{\mathcal K}
\newcommand{\cl}{\operatorname{cl}}
\newcommand{\St}{\operatorname{St}}

\newcommand{\diag}{\Delta}

\journal{Journal}

\begin{document}

\begin{frontmatter}



\title{Every rectifiable $p$-space is a $D$-space\tnoteref{t1}}
\tnotetext[t1]{This research was supported by the National Natural Science Foundation of China (Nos. 12471070), and the Foundation of PhD start-up of Suqian University (Nos. 2024XRC003).}


\author[M. Bao]{Meng Bao}
\ead{mengbao95213@163.com}
\address[M. Bao]{School of Mathematics, Suqian University, Suqian 223800, China}

\begin{abstract}
Let $G$ be a Tychonoff rectifiable space, let $e$ be the distinguished
point of a chosen rectification, and let $H$ be a compact subset of $G$
containing $e$ and having countable character in $G$.
We consider the map $\Phi(x)=p(x,H)$ into the Vietoris hyperspace of
compact subsets and prove that $\Phi$ is perfect and that its image is
metrizable, which implies that every Tychonoff rectifiable $p$-space admits a perfect surjection
onto a metrizable space and is therefore paracompact, further is a $D$-space. Therefore, every Tychonoff feathered topological gyrogroup is paracompact and is a $D$-space.
\end{abstract}





\end{frontmatter}


\section{Introduction}

The concept of rectifiable spaces was introduced by A.V. Arhangel'ski\v\i ~\cite{Aav80} as non-associative generalizations of topological groups in 1980. A topological space $G$ is called a \emph{rectifiable space} if there exist a surjective homeomorphism $\varphi:G\times G\longrightarrow G\times G$ and an element $e\in G$ such that $\pi_1\circ\varphi=\pi_1$ and, for every $x\in G$, $\varphi(x,x)=(x,e),$ where $\pi_1:G\times G\to G$ denotes the projection onto the first coordinate. If $G$ is a rectifiable space, then $\varphi$ is called a \emph{rectification} on $G$. It is well-known that every topological group is a rectifiable space with the map $\varphi(x,y)=(x,x^{-1}y)$, and Uspenski\v\i ~noted in \cite{UVV,UVV89} that the 7-dimensional sphere $S^{7}$ is an example of a compact rectifiable space, which does not admit topological group topology. Then Alexandra S. Gul'ko \cite{Alexan} showed that every first-countable Hausdorff rectifiable space is metrizable, which generalized the classical Birkhoff-Kakutani Theorem of topological groups. Then Banakh, Lin, and Peng investigated rectifiable spaces with generalized metric properties and obtained a series of results, see \cite{Banakh, LF, LF1, LF2}. In particular, A.V. Arhangel'ski\v\i ~and M.M. Choban posed the following questions in \cite{Aav2010}.

\begin{question}(\cite[Problem 5.9]{Aav2010})\label{p-paracompact}
Is every rectifiable $p$-space paracompact?
\end{question}

\begin{question}(\cite[Problem 5.11]{Aav2010})\label{p-D}
Is every rectifiable $p$-space a $D$-space?
\end{question}

In this paper, we show that every rectifiable $p$-space is paracompact, which deduces that every rectifiable $p$-space is a $D$-space, so the two results give affirmative answers to Questions \ref{p-paracompact} and \ref{p-D}.

\section{Preliminaries}

Throughout this paper, if not specified, we assume that all topological spaces are $T_{1}$ spaces. Moreover, the set of all positive integers denoted by $\mathbb{N}$ and the first infinite ordinal denoted by $\omega$. The reader may consult \cite{AA2008, E, linbook} for notation and terminology not explicitly given here.

First, we recall some basic properties of rectifiable spaces.

\begin{proposition}\emph{(\cite[Proposition 2.1]{Alexan})}\label{def:rectifiable}
A topological space $X$ is rectifiable if and only if there are two
continuous mappings $p,q:X\times X\to X$ such that, for all $x,y\in X$ and some $e\in X$, the following identities hold:
 $$p(x,q(x,y))=q(x,p(x,y))=y,\qquad q(x,x)=e.$$
\end{proposition}

Put $L_x(y)=p(x,y)$ and, for $H\subseteq G$, write $xH=p(x,H)$. It follows from Proposition \ref{def:rectifiable} that $L_x$ is a
homeomorphism whose inverse is $q(x,\cdot)$, and that $p(x,e)=p(x,q(x,x))=x.$

\begin{definition}\label{def:p-space}(\cite{AA2008})
A Tychonoff space $X$ is called a $p$-space if there are a Hausdorff
compactification $bX$ and a sequence $(\gamma_n)_{n\in\N}$ of
families of open subsets of $bX$ such that, for every $x\in X$,
\begin{equation}\label{eq:pluming}
 x\in\bigcap_{n\in\N}\St(x,\gamma_n)\subseteq X,\qquad
 \St(x,\gamma_n)=\bigcup\{U\in\gamma_n:x\in U\}.
\end{equation}
\end{definition}

\begin{definition}[Countable character]\label{def:outer-character}
Let $H\subseteq X$. A family $\{U_n:n\in\mathbb{N}\}$ of open subsets of $X$
is called a countable open neighborhood base for $H$ in $X$ if
$H\subseteq U_n$ for every $n$, and for every open set $O\subseteq X$
with $H\subseteq O$, there is an $n\in \mathbb{N}$ such that $U_n\subseteq O$.
The existence of such a family is denoted by $\chi(H,X)\leq\omega$.
\end{definition}

Recall that a rectifiable space $X$ is {\it feathered} if it contains a non-empty compact set $K$ of countable character in $X$. It is well-known that every $p$-space is feathered, so if $X$ is a $p$-space as in Definition~\ref{def:p-space}, then for every $x\in X$ there is a compact set $H\subseteq X$ containing $x$ such that $\chi(H,X)\leq\omega$.

\begin{definition}
A continuous surjection $f:X\to Y$ between Hausdorff spaces is called
perfect if it is closed and every fiber $f^{-1}(y)$ is compact.
A space is called paracompact if every open cover has a locally finite
open refinement.
\end{definition}

\begin{definition}[Vietoris hyperspace]\label{def:vietoris}
For a Hausdorff space $X$, let $\K(X)$ denote the set of all nonempty
compact subsets of $X$. We equip it with the Vietoris topology
generated by the following sets, where $U\subseteq X$ is open:
\[
 U^+=\{A\in\K(X):A\subseteq U\},\qquad
 U^-=\{A\in\K(X):A\cap U\ne\varnothing\}.
\]
Equivalently, a base consists of the sets
\[
 \langle U_1,\ldots,U_m\rangle
 =\left\{A\in\K(X): A\subseteq\bigcup_{j=1}^m U_j,\
       A\cap U_j\ne\varnothing\ (1\le j\le m)\right\}.
\]
\end{definition}

\begin{lemma}\label{lem:net-compact}
Let $A$ be a compact subset of a topological space $X$. If a net
$(x_i)_{i\in I}$ is eventually in every open set containing $A$,
then it has a cluster point in $A$ and has a subnet converging to
some point of $A$.
\end{lemma}

\begin{proof}
Suppose that the net has no cluster point in $A$. For every $a\in A$,
there are an open neighborhood $V_a$ of $a$ and an index $i_a$
such that $x_i\notin V_a$ whenever $i\geq i_a$. Clearly, $\{V_{a}:a\in A\}$ is an open cover of $A$. Since $A$ is compact, there exists finitely many subsets of $\{V_{a}:a\in A\}$ cover $A$, denoted by $V_{a_1},\ldots,V_{a_m}$. Choose a
common upper bound of $i_{a_1},\ldots,i_{a_m}$. The net is then
eventually outside $\bigcup_{j=1}^mV_{a_j}$, contrary to the
assumption. Thus there is a cluster point $a\in A$, and the standard
characterization of cluster points of nets yields a subnet converging
to $a$.
\end{proof}

\begin{lemma}\label{lem:anchored}
Let $X$ be Hausdorff, and let $\Psi:X\to\K(X)$ be continuous with
$x\in\Psi(x)$ for every $x\in X$. Then $\Psi$ is a perfect map onto
its image.
\end{lemma}

\begin{proof}
We first show that $\K(X)$ is Hausdorff. Let $A,B\in\K(X)$ with
$A\ne B$, and, without loss of generality, choose $a\in A\setminus B$.
Since $X$ is Hausdorff and $B$ is compact, there are disjoint open
sets $U,V\subseteq X$ such that $a\in U$ and $B\subseteq V$.
Then $U^-$ and $V^+$ are disjoint Vietoris neighborhoods of $A$ and
$B$, respectively.

Let $F\subseteq X$ be closed and take
$A\in\cl_{\K(X)}\Psi(F)$. Choose a net $x_i\in F$ such that
$\Psi(x_i)\to A$. Given an open set $U\supseteq A$, the upper
Vietoris neighborhood $U^+$ shows that eventually
$\Psi(x_i)\subseteq U$, and hence $x_i\in U$. By
Lemma~\ref{lem:net-compact}, there exists a subnet $x_{i_j}$ converging to
$x\in A$. Since $F$ is closed, $x\in F$. Since $\Psi$ is continuous, we obtain
$\Psi(x_{i_j})\to\Psi(x)$, while this subnet also converges to $A$.
As $\K(X)$ is Hausdorff, we have $\Psi(x)=A$. This proves that $\Psi(F)$
is closed.

For each $A\in\Psi(X)$, the fiber $\Psi^{-1}(A)$ is closed in $X$,
and the assumption implies $\Psi^{-1}(A)\subseteq A$. Thus every
fiber is compact.
\end{proof}

\section{Main results}

\begin{proposition}\label{prop:Phi-perfect}
Let $G$ be a Tychonoff rectifiable space. Suppose that $H\subseteq G$ is compact, $e\in H$, and $\chi(H,G)\leq\omega$. Define
\[
 \Phi:G\longrightarrow Y,\qquad \Phi(x)=xH,
 \qquad Y=\{xH:x\in G\}\subseteq\K(G),
\]
where $Y$ carries the Vietoris subspace topology. Then the map
$\Phi:G\to Y$ is perfect and $Y$ is Hausdorff.
\end{proposition}

\begin{proof}
Each $\Phi(x)=p(x,H)$ is nonempty and compact. Fix $x_0\in G$ and
suppose that $\langle U_1,\ldots,U_m\rangle$ contains $\Phi(x_0)$.
Put $U=\bigcup_{j=1}^{m}U_j$. Since $p$ is jointly continuous and $H$ is compact, there is an open neighborhood $V_0$ of $x_0$ such that
\[
 p(V_0\times H)\subseteq U.
\]
Indeed, for each $h\in H$ choose a product neighborhood whose image
is contained in $U$, and then use a finite subcover in the second
coordinate. For each $j$, choose $h_j\in H$ such that
$p(x_0,h_j)\in U_j$, and choose an open neighborhood $V_j$ of
$x_0$ such that $p(V_j\times\{h_j\})\subseteq U_j$. For
$V=\bigcap_{j=0}^mV_j$, we have
\[
 \Phi(V)\subseteq\langle U_1,\ldots,U_m\rangle.
\]
Thus $\Phi$ is continuous. Since $p(x,e)=p(x,q(x,x))=x$ and $e\in H$,
we have $x\in\Phi(x)$. By Lemma~\ref{lem:anchored}, $\Phi$ is perfect, and $Y$ is Hausdorff as a subspace of a Hausdorff hyperspace.
\end{proof}

\begin{lemma}[Three basic properties of perfect maps]
\label{lem:perfect-properties}\emph{(\cite{E})}
Let $f:X\to Y$ be a perfect map between Hausdorff spaces. Then:

1. $f^{-1}(B)$ is compact for every compact subset $B\subseteq Y$.

2. If $g:X'\to Y'$ is also a perfect map between Hausdorff spaces, then $f\times g:X\times X'\to Y\times Y'$ is perfect.

3. If $Y$ is paracompact, then $X$ is paracompact.
\end{lemma}

\begin{remark}
A continuous closed surjection is a quotient map. Consequently,
the Vietoris subspace topology on $Y$ is also the quotient topology
associated with the equivalence relation
$x\sim y$ if and only if $xH=yH$. We do not assert that $\Phi$
is an open map.
\end{remark}

\begin{lemma}[A scalar function for a compact set]
\label{lem:scalar}
Let $X$ be Tychonoff, and let $H\subseteq X$ be nonempty and compact
with $\chi(H,X)\leq\omega$. Then there is a continuous function
$f:X\to[0,1]$ such that
\begin{equation}\label{eq:scalar-properties}
 f^{-1}(0)=H,\qquad
 \{\{f<2^{-n}\}:n\in\N\}\text{ is an open neighborhood base
 for }H.
\end{equation}
In particular, if $f(t_n)\to0$, then
$H\cup\{t_n:n\in\N\}$ is compact.
\end{lemma}

\begin{proof}
Choose a countable open neighborhood base $\{U_n:{n\in\N}\}$ for $H$. For every open set $U\supseteq H$, we first construct a continuous function $f_U:X\to[0,1]$ such that $f_U|_H=0$ and $f_U|_{X\setminus U}=1$. If $U=X$, take the zero function. Otherwise, for each $h\in H$, complete regularity gives a continuous function $g_h:X\to[0,1]$ such that $g_h(h)=0$ and
$g_h|_{X\setminus U}=1$. Choose $h_1,\ldots,h_m$ such that the sets
$\{g_{h_j}<1/2\}$ cover $H$. Put
\[
 g=\min_{1\leq j\leq m}g_{h_j},\qquad
 f_U=\max\{0,2g-1\}.
\]
This is the required function.

Let $f_n=f_{U_n}$ and define
\[
 f=\sum_{n=1}^{\infty}2^{-n}f_n.
\]
The series converges uniformly, so $f$ is continuous and takes
values in $[0,1]$. If $x\notin U_n$, then $f_n(x)=1$, and hence
$f(x)\geq2^{-n}$. Therefore,
\begin{equation}\label{eq:sublevel-containment}
 H\subseteq\{f<2^{-n}\}\subseteq U_n.
\end{equation}
Since $\bigcap_nU_n=H$, we obtain $f^{-1}(0)=H$, and
\eqref{eq:sublevel-containment} gives the asserted neighborhood-base property.

Suppose that $f(t_n)\to0$. For every open set $O\supseteq H$,
all sufficiently large $n$ satisfy $t_n\in O$. Let
$T=H\cup\{t_n:n\in\N\}$ and $\mathcal U$ be an arbitrary open cover of $T$. Since $H$
is compact and $H\subseteq T\subseteq X$, there exist finitely many members
$U_1,\ldots,U_m\in\mathcal U$ such that
$
H\subseteq\bigcup_{k=1}^{m}U_k.
$
Put $V=\bigcup_{k=1}^{m}U_k$. Since $V$ is open in the
subspace $T$, there exists an open set $O\subseteq X$ such that
$$
V=T\cap O.
$$
In particular, $H\subseteq O$.

By the hypothesis, there exists $N\in\mathbb N$ such that
$t_n\in O$ for every $n\geq N$. Since $t_n\in T$, it follows that
$$
t_n\in T\cap O=V,\qquad n\geq N.
$$
Consequently,
$$
T\setminus V\subseteq\{t_1,\ldots,t_{N-1}\},
$$
and hence $T\setminus V$ is finite.

We can find $U_{x_{1}},\ldots,U_{x_{r}}\in \mathcal U$ such that $T\setminus V\subseteq \bigcup_{j=1}^{r}U_{x_{j}}$. So $T\subseteq \bigcup_{k=1}^{m}U_{k}\cup \bigcup_{j=1}^{r}U_{x_{j}}$, which deduces that $T$ is compact.

\end{proof}

\begin{remark}
In Lemma~\ref{lem:scalar}, the equality $f^{-1}(0)=H$ alone is
not sufficient to imply compactness control. For example,
$g(t)=t^2/(1+t^4)$ is continuous on $\R$ and has compact zero set
$\{0\}$, but $g(n)\to0$ while $\{0\}\cup\N$ is not compact.
\end{remark}

\begin{lemma}[A continuous kernel and compactness control]
\label{lem:delta}
Let $G$ be a Tychonoff space endowed with a structure $(p,q,e)$ as in
Proposition~\ref{def:rectifiable}. Suppose that $H\subseteq G$ is
compact, $e\in H$, and $\chi(H,G)\leq\omega$. Define
\[
 \Phi:G\longrightarrow Y,\qquad \Phi(x)=xH,
 \qquad Y=\{xH:x\in G\}\subseteq\K(G),
\]
where $Y$ carries the Vietoris subspace topology. Let $f$ be the
function from Lemma~\ref{lem:scalar}, and define
\begin{equation}\label{eq:delta}
 \delta(x,y)=\max_{h\in H}
 \max\bigl\{f(q(x,p(y,h))),\ f(q(y,p(x,h)))\bigr\}.
\end{equation}
Then $\delta:G\times G\to[0,1]$ is continuous and symmetric, and
\begin{align}
 \delta(x,y)=0&\quad\Longleftrightarrow\quad \Phi(x)=\Phi(y),
   \label{eq:kernel}\\
 f(q(x,y))&\leq\delta(x,y).\label{eq:delta-bound}
\end{align}
Moreover, it satisfies the following compactness-control condition:
\begin{equation}\label{eq:compact-control}
 \begin{gathered}
 K\subseteq G\text{ compact},\quad x_n\in K,\quad
 \delta(x_n,y_n)\longrightarrow0\\
 \Longrightarrow\quad
 \text{there is a compact }L\subseteq G
 \text{ such that }y_n\in L\text{ for all }n.
 \end{gathered}
\end{equation}
\end{lemma}

\begin{proof}
We divide the proof into  steps.

{\bf Step 1.} Define $F:G\times G\times H\longrightarrow [0,1]$
by
$F(x,y,h)=\max\{
f(q(x,p(y,h))),
f(q(y,p(x,h)))
\}.
$
We show that F is continuous.

Since $p:G\times G\to G$ is continuous and the coordinate projection $(x,y,h)\longmapsto (y,h)$ is continuous, the mapping $(x,y,h)\longmapsto p(y,h)$ is continuous. Consequently, the mapping
$
(x,y,h)\longmapsto (x,p(y,h))
$
is continuous. By the continuity of $q:G\times G\to G$, the composition
$
(x,y,h)\longmapsto q(x,p(y,h))
$
is continuous. Since $f:G\to[0,1]$ is continuous, it follows that
$
(x,y,h)\longmapsto f(q(x,p(y,h)))
$
is continuous. By the same argument, the mapping
$
(x,y,h)\longmapsto f(q(y,p(x,h)))
$
is also continuous.

Finally, the maximum function
$$
m:[0,1]\times[0,1]\longrightarrow[0,1],
\qquad m(s,t)=\max{\{s,t\}},
$$
is continuous. Hence, by composition, F is continuous on $G\times G\times H$.

\bigskip
{\bf Step 2.} We show that the maximum in the definition of $\delta$ exists and $\delta$ is continuous and symmetric.

Put $Z=G\times G$, and regard $F$ as a continuous function on $Z\times H$. Thus,
$\delta(z)=\max_{h\in H}F(z,h)$ for every $z\in Z$.
Since $H$ is compact, the maximum is attained for every $z\in Z$. It is obvious that $\delta$ is symmetric and we prove that $\delta$ is both upper and lower semicontinuous.

First, we prove upper semicontinuity. Fix $z_0\in Z$ and $\varepsilon>0$, and put $M=\delta(z_0)$. For each $h\in H$, we have $F(z_0,h)\leq M$. By the continuity of $F$ at $(z_0,h)$, there exist open neighborhoods $U_h$ of $z_0$ in $Z$ and $V_h$ of $h$ in $H$ such that
$F(z,h')<F(z_0,h)+\frac{\varepsilon}{2}\leq M+\frac{\varepsilon}{2}$
whenever $z\in U_h$ and $h'\in V_h$.

Clearly, the family $\{V_h:h\in H\}$ is an open cover of $H$. Since $H$ is compact, there exist $h_1,\ldots,h_n\in H$ such that $H=\bigcup_{i=1}^{n}V_{h_i}$. Set $U=\bigcap_{i=1}^{n}U_{h_i}$. Then $U$ is an open neighborhood of $z_0$. For any $z\in U$ and $h'\in H$, there exists $i\in{1,\ldots,n}$ such that $h'\in V_{h_i}$. Since $z\in U_{h_i}$, it follows that $F(z,h')<M+\frac{\varepsilon}{2}$. Taking the maximum over all $h'\in H$, we obtain $\delta(z)\leq M+\frac{\varepsilon}{2}<M+\varepsilon$. Consequently, $\delta$ is upper semicontinuous at $z_0$.

Next, we prove lower semicontinuity. Since $H$ is compact, there exists $h_0\in H$ such that $F(z_0,h_0)=\max_{h\in H}F(z_0,h)=\delta(z_0)$. As $F$ is continuous at $(z_0,h_0)$, there exist open neighborhoods $U$ of $z_0$ in $Z$ and $V$ of $h_0$ in $H$ such that $|F(z,h)-F(z_0,h_0)|<\varepsilon$ whenever $z\in U$ and $h\in V$. In particular, taking $h=h_0$, we obtain $F(z,h_0)>F(z_0,h_0)-\varepsilon=\delta(z_0)-\varepsilon$ for every $z\in U$.

On the other hand, by the definition of $\delta$, we have $\delta(z)=\max_{h\in H}F(z,h)\geq F(z,h_0)$. Therefore, $\delta(z)>\delta(z_0)-\varepsilon$ for every $z\in U$. This shows that $\delta$ is lower semicontinuous at $z_0$.

Since $z_0$ was arbitrary, $\delta$ is both upper and lower semicontinuous on $Z$, and hence is continuous on $G\times G$.

\bigskip
{\bf Step 3.} We show that \eqref{eq:kernel} \eqref{eq:delta-bound} \eqref{eq:compact-control}.

Using $f^{-1}(0)=H$ and $L_x^{-1}=q(x,\cdot)$, we obtain
\begin{align*}
 \delta(x,y)=0
 &\Longleftrightarrow q(x,p(y,H))\subseteq H
      \ \text{and}\ q(y,p(x,H))\subseteq H\\
 &\Longleftrightarrow p(y,H)\subseteq p(x,H)
      \ \text{and}\ p(x,H)\subseteq p(y,H)\\
 &\Longleftrightarrow \Phi(x)=\Phi(y).
\end{align*}
Taking $h=e$ in \eqref{eq:delta} and using $p(y,e)=y$ gives
\eqref{eq:delta-bound}.

To prove \eqref{eq:compact-control}, put
$t_n=q(x_n,y_n)$. By \eqref{eq:delta-bound}, $f(t_n)\to0$.
Lemma~\ref{lem:scalar} shows that
$T=H\cup\{t_n:n\in\N\}$ is compact. Hence
$L=p(K\times T)$ is compact, and
\[
 y_n=p(x_n,q(x_n,y_n))=p(x_n,t_n)\in L.
\]
\end{proof}

We first give a quotient-space lemma that is independent of the
rectifiable operations. To make explicit the use of the external
metrization theorem, we begin with the language of entourages.

\begin{definition}[Relation sections and locally uniform bases]
\label{def:local-uniform}
Let $Y$ be a topological space. A relation $R\subseteq Y\times Y$
containing the diagonal $\diag_Y$ is called an entourage; write
\[
 R[a]=\{b\in Y:(a,b)\in R\}.
\]
The set $R^k[a]$ consists of all points reachable from $a$ by a
chain of $k$ $R$-steps. A family $\mathcal B$ is called an
entourage base compatible with the topology of $Y$ if it is
downward directed under finite intersections and, for every
$a\in Y$, the family $\{R[a]:R\in\mathcal B\}$ is a neighborhood
base at $a$. For a base consisting of symmetric relations, the
local uniformity condition needed here is
\begin{equation}\label{eq:local-uniform}
 \forall a\in Y\ \forall O\ni a\text{ open}\ \exists R\in\mathcal B:
       R^3[a]\subseteq O.
\end{equation}
This formulation in the symmetric case is consistent with the
notion of a locally uniform entourage base in
\cite[Definition 3.4.1, pp.~22--23; Proposition 3.5.2, p.~24]
{Banakh2017}.
\end{definition}

\begin{theorem}[Moore's metrization theorem]
\label{ext:metrization}\emph{(\cite{E,Takemi2010})}
Let $Y$ be a $T_0$ space. Suppose there is a sequence of open covers
$\{\mathcal U_n:{n\in\N}\}$ such that, for every $a\in Y$ and every
open neighborhood $O$ of $a$, there are an open neighborhood
$V\ni a$ and an $n$ satisfying
\[
 \St(V,\mathcal U_n)\subseteq O,\qquad
 \St(V,\mathcal U_n)=
 \bigcup\{U\in\mathcal U_n:U\cap V\ne\varnothing\}.
\]
Then $Y$ is metrizable.
\end{theorem}

This criterion is given in Engelking
\cite[Theorem 5.4.2 and the preceding definition, p.~330]{E}.
Banakh \cite[Theorem 3.5.4, p.~25]{Banakh2017} formulates it as
follows: a $T_0$ space is metrizable if and only if it has a
countable locally uniform entourage base. We first verify local
uniformity and then construct the required open covers directly,
so that all hypotheses needed for the final step are explicit.

\begin{lemma}[Metrizability of quotients with compact fibers]
\label{lem:quotient-metric}
Let $X,Y$ be nonempty Hausdorff spaces, and let $\pi:X\to Y$ be a
perfect surjection. Suppose that $\delta:X\times X\to[0,\infty)$
is continuous and symmetric and satisfies
\begin{equation}\label{eq:abstract-kernel}
 \delta(x,y)=0\quad\Longleftrightarrow\quad\pi(x)=\pi(y).
\end{equation}
Assume, in addition, that for every compact set $K\subseteq X$
and any sequences $\{x_n\}_{n\in \N},\{y_n\}_{n\in \N}$,
\begin{equation}\label{eq:abstract-control}
 x_n\in K,\quad\delta(x_n,y_n)\to0
 \quad\Longrightarrow\quad
 \{y_n:n\in\N\}\text{ is contained in a compact subset of }X.
\end{equation}
Then $Y$ is metrizable.
\end{lemma}

\begin{proof}
For each $a\in Y$, put $C_a=\pi^{-1}(a)$. These sets are nonempty
and compact. Define
\begin{equation}\label{eq:D}
 D(a,b)=\max\{\delta(x,y):x\in C_a,\ y\in C_b\}.
\end{equation}
The maximum exists and is finite because $C_a\times C_b$ is compact.
By \eqref{eq:abstract-kernel},
\begin{equation}\label{eq:D-zero}
 D(a,b)=D(b,a),\qquad D(a,b)=0\Longleftrightarrow a=b.
\end{equation}

\medskip\noindent\textbf{Step 1: Upper semicontinuity.}
For every $r>0$, we have the exact identity
\begin{equation}\label{eq:D-usc}
 \{(a,b):D(a,b)<r\}
 =Y^2\setminus(\pi\times\pi)
       (\{(x,y):\delta(x,y)\ge r\}).
\end{equation}

Since $C_a\times C_b$ is compact and $\delta$ is continuous,
the maximum defining $D(a,b)$ is attained. Consequently,
for every $(a,b)\in Y^2$,
\[
\begin{aligned}
D(a,b)<r
&\Longleftrightarrow
\delta(x,y)<r
\quad\text{for all }(x,y)\in C_a\times C_b\\
&\Longleftrightarrow
(a,b)\notin(\pi\times\pi)(E_r),
\end{aligned}
\]
where $E_r=\{(x,y)\in X\times X:\delta(x,y)\ge r\}$.
Thus the asserted identity follows.

Since $\delta$ is continuous and $[r,\infty)$ is closed in
$[0,\infty)$, the set
\[
E_r=\delta^{-1}([r,\infty))
=\{(x,y)\in X\times X:\delta(x,y)\ge r\}
\]
is closed in $X\times X$. By Lemma~\ref{lem:perfect-properties}(ii),
the map $\pi\times\pi:X\times X\to Y\times Y$ is closed.
Consequently, $(\pi\times\pi)(E_r)$ is closed in $Y\times Y$. Thus  $\{(a,b):D(a,b)<r\}=Y^2\setminus(\pi\times\pi)(\{(x,y):\delta(x,y)\ge r\})$ is open.
This proves that $D$ is upper semicontinuous. In particular, every
ball
\[
 B_D(a,r)=\{b\in Y:D(a,b)<r\}
\]
is an open neighborhood of $a$.

\medskip\noindent\textbf{Step 2: The balls generate the original topology.}
Fix $a\in Y$ and an open neighborhood $O$ of $a$. Suppose that
there is no $r>0$ such that $B_D(a,r)\subseteq O$. Then we can
choose $b_n\notin O$ with $D(a,b_n)<1/n$. Fix $x\in C_a$ and
choose $y_n\in C_{b_n}$. We have
\[
 \delta(x,y_n)\leq D(a,b_n)\longrightarrow0.
\]
Applying \eqref{eq:abstract-control} to the compact set $\{x\}$,
we obtain a compact set $L$ containing all $y_n$. Choose a
convergent subnet $y_{n_j}\to y\in L$. Continuity gives
$\delta(x,y)=0$, so $\pi(y)=a$. On the other hand,
$y_n\in\pi^{-1}(Y\setminus O)$, which is closed, and hence
$y\in\pi^{-1}(Y\setminus O)$, a contradiction. Therefore,
\begin{equation}\label{eq:D-base}
 \{B_D(a,1/n):n\in\N\}\text{ is an open neighborhood base at }a.
\end{equation}

\medskip\noindent\textbf{Step 3: Coherence of two successive small steps.}
We prove that, for every fixed $a\in Y$ and any sequences $\{a_n\}_{n\in\mathbb N}$ and $\{b_n\}_{n\in\mathbb N}$ in $Y$,
\begin{equation}\label{eq:coherence}
 D(a,a_n)\to0,\quad D(a_n,b_n)\to0
 \quad\Longrightarrow\quad D(a,b_n)\to0.
\end{equation}

By \eqref{eq:D-base}, the condition $D(a,a_n)\to0$ implies that $a_n\to a$. Hence the set $S=\{a\}\cup\{a_n:n\in\mathbb N\}$ is compact. Since $\pi$ is perfect, Lemma~\ref{lem:perfect-properties}(i) implies that $K=\pi^{-1}(S)$ is compact. For each $n\in\mathbb N$, choose $x_n\in C_{a_n}$ and $y_n\in C_{b_n}$. Then $x_n\in K$ and
$
\delta(x_n,y_n)\leq D(a_n,b_n)\longrightarrow0.
$
By \eqref{eq:abstract-control}, there exists a compact subset $L$ of $X$ containing $\{y_n:n\in\mathbb N\}$.

We first show that $b_n\to a$. Suppose, to the contrary, that $b_n$ does not converge to $a$. Then there exists an open neighborhood $O$ of $a$ such that, for every $N\in\mathbb N$, there is some $n\geq N$ satisfying $b_n\notin O$. Thus we can choose a strictly increasing sequence $(n_k)_{k\in\mathbb N}$ such that $b{n_k}\notin O$ for every $k\in\mathbb N$.

Since $x_{n_k}\in K$ and $y_{n_k}\in L$ for every $k\in\mathbb N$, and $K\times L$ is compact, the net ${(x_{n_k},y_{n_k})}_{k\in\mathbb N}$ has a convergent subnet. Denote this subnet by
$
{(x{n_{k_\lambda}},y_{n_{k_\lambda}})}_{\lambda\in\Lambda},
$
and suppose that
$
(x{n_{k_\lambda}},y_{n_{k_\lambda}})
\longrightarrow (x,y)\in K\times L.
$

We claim that $\pi(x)=a$. Indeed, since $\pi(x_n)=a_n$ and $a_n\to a$, we have $\pi(x_{n_{k_\lambda}})=a_{n_{k_\lambda}}\to a$. On the other hand, the continuity of $\pi$ gives $\pi(x_{n_{k_\lambda}})\to\pi(x)$. Since $Y$ is Hausdorff, the uniqueness of limits of nets yields $\pi(x)=a$.

Moreover, by the continuity of $\delta$ and the inequality
$
0\leq\delta(x_n,y_n)\leq D(a_n,b_n)\longrightarrow0,
$
we obtain
$
\delta(x,y)
=\lim_{\lambda}\delta(x_{n_{k_\lambda}},y_{n_{k_\lambda}})
=0.
$
It follows from \eqref{eq:abstract-kernel} that $\pi(x)=\pi(y)$. Consequently, $\pi(y)=a$.

However, since $b_{n_k}\notin O$ for every $k\in\mathbb N$, we have
$y_{n_{k_\lambda}}\in\pi^{-1}(Y\setminus O)$
for every $\lambda\in\Lambda.$
The set $\pi^{-1}(Y\setminus O)$ is closed in $X$, because $\pi$ is continuous and $Y\setminus O$ is closed in $Y$. Hence, by the convergence $y_{n_{k_\lambda}}\to y$, we obtain $y\in\pi^{-1}(Y\setminus O)$, which implies that $\pi(y)\notin O$. This contradicts $\pi(y)=a\in O$. Therefore, $b_n\to a$.

Finally, let $r>0$. By Step 1, $B_D(a,r)$ is an open neighborhood of $a$. Since $b_n\to a$, there exists $N\in\mathbb N$ such that $b_n\in B_D(a,r)$ for every $n\geq N$. By the definition of $B_D(a,r)$, this means that $D(a,b_n)<r$ whenever $n\geq N$. Since $r>0$ is arbitrary, we conclude that $D(a,b_n)\to0$. This completes the proof of \eqref{eq:coherence}.

\medskip\noindent\textbf{Step 4: Local three-step control.}
We prove that, for every fixed $a\in Y$ and every $\varepsilon>0$, there exists $\theta>0$ such that, for all $b,c,d\in Y$,
\begin{equation}\label{eq:three-chain}
D(a,b),D(b,c),D(c,d)<\theta
\quad\Longrightarrow\quad D(a,d)<\varepsilon.
\end{equation}

Suppose, to the contrary, that this assertion fails for some $a\in Y$ and some $\varepsilon>0$. Then, for every $n\in\mathbb N$, there exist $b_n,c_n,d_n\in Y$ such that
$
D(a,b_n)<\frac1n, D(b_n,c_n)<\frac1n, D(c_n,d_n)<\frac1n, D(a,d_n)\geq\varepsilon.
$
In particular,
$
D(a,b_n)\longrightarrow 0, D(b_n,c_n)\longrightarrow 0.
$
By \eqref{eq:coherence}, we obtain
$
D(a,c_n)\longrightarrow 0.
$
Moreover,
$
D(a,c_n)\longrightarrow 0, D(c_n,d_n)\longrightarrow 0.
$
Applying (15) again, we obtain
$
D(a,d_n)\longrightarrow 0,
$
which contradicts $D(a,d_n)\geq\varepsilon$ for every $n$.

Therefore, the asserted three-step control property holds.

\medskip\noindent\textbf{Step 5: Explicit verification of the metrization criterion.}

Let $ R_n=\{(a,b)\in Y^2:D(a,b)<2^{-n}\}, n\in\N.$
By Steps 1 and 2 and \eqref{eq:D-zero}, each $R_n$ is a symmetric
open relation containing the diagonal, $R_{n+1}\subseteq R_n$,
and, for every $a$, the family $\{R_n[a]\}$ is a neighborhood base
at $a$. The decreasing property implies downward directedness
under finite intersections. Given $a\in Y$ and an open neighborhood
$O$ of $a$, first choose $\varepsilon>0$ such that
$B_D(a,\varepsilon)\subseteq O$, and then choose $\theta>0$ by
\eqref{eq:three-chain}. Choose $n$ with $2^{-n}<\theta$. We obtain
\begin{equation}\label{eq:R-three}
 R_n^3[a]\subseteq B_D(a,\varepsilon)\subseteq O.
\end{equation}
Thus $\{R_n:n\in\N\}$ satisfies all the conditions in
Definition~\ref{def:local-uniform}. This already gives the
locally uniform base criterion in
\cite[Theorem 3.5.4]{Banakh2017}.

For a direct application of External Theorem~\ref{ext:metrization},
we spell out the open-cover condition pointwise. Put
\[
 \mathcal U_n=\{R_n[b]:b\in Y\},\qquad V=R_n[a].
\]
This is an open cover, and $V$ is an open neighborhood of $a$.
If $d\in\St(V,\mathcal U_n)$, then there are $b\in Y$ and
$c\in V\cap R_n[b]$ such that $d\in R_n[b]$. By symmetry, we have
the three-step chain
$a\mathrel{R_n}c\mathrel{R_n}b\mathrel{R_n}d$.
Consequently,
\[
 \St(V,\mathcal U_n)\subseteq R_n^3[a]\subseteq O.
\]
Since $Y$ is Hausdorff, it is in particular $T_0$, and
External Theorem~\ref{ext:metrization} applies. Hence $Y$ is
metrizable.
\end{proof}

\begin{theorem}
\label{ext:stone}\emph{(\cite[Corollary 1, p.~979]{Stone1948},\cite[Theorem 5.1.3, p.~300]{E})}
Every metric space is paracompact.
\end{theorem}

The following result is immediate according to Proposition \ref{prop:Phi-perfect}, Lemmas \ref{lem:delta}, \ref{lem:quotient-metric} and Theorem \ref{ext:stone}.

\begin{theorem}[Metrizability of the image of compact translates]
\label{thm:main}
Let $G$ be a Tychonoff space endowed with a structure $(p,q,e)$ as in
Proposition~\ref{def:rectifiable}. Suppose that $H\subseteq G$ is
compact, $e\in H$, and $\chi(H,G)\leq\omega$. Define
\[
 \Phi:G\longrightarrow Y,\qquad \Phi(x)=xH,
 \qquad Y=\{xH:x\in G\}\subseteq\K(G),
\]
where $Y$ carries the Vietoris subspace topology. Then $\Phi$ is a
perfect map, $Y$ is metrizable, and $G$ is paracompact.
\end{theorem}

Since every $p$-space is feathered, we obtain the following results, which provide affirmative answers to Questions \ref{p-paracompact} and \ref{p-D}.

\begin{corollary}\label{cor:p-space}
Every Tychonoff rectifiable $p$-space admits a perfect surjection
onto a metrizable space and is therefore paracompact.
\end{corollary}

\begin{corollary}\label{cor:p-D}
Every Tychonoff rectifiable $p$-space is a $D$-space.
\end{corollary}

\section{Two problems of topological gyrogroups}

A.A. Ungar \cite{UA1988,UA2002} introduced the concept of gyrogroups from the research of the $c$-ball of relativistically admissible velocities in 1980s. In 2017, W. Atiponrat \cite{AW} posed the concept of topological gyrogroups as a generalization of topological groups and found that some classical examples of gyrogroups equipped with standard topology are topological gyrogroups but not topological groups. By further study on the M\"{o}bius gyrogroups, Bao and Lin \cite{BL} introduced the concept of strongly topological gyrogroups and showed that a strongly topological gyrogroup $G$ is feathered if and only if it contains a compact $L$-subgyrogroup $H$ such that the quotient space $G/H$ is metrizable, which deduces that every feathered strongly topological gyrogroup is paracompact, and is a $D$-space. About general topological gyrogroups, Bao and Lin \cite{BL} posed the following questions.

\begin{question}\label{kk}
If a topological gyrogroup is a $p$-space, is it paracompact?
\end{question}

\begin{question}\label{jj}
If a topological gyrogroup is a $p$-space, is it a $D$-space?
\end{question}

Note that Cai, Lin and He in \cite{CZ} proved that every topological gyrogroup is a rectifiable space, hence the following results are obtained by Theorem \ref{thm:main}, Corollaries \ref{cor:p-space} and \ref{cor:p-D}, which give affirmative answers to Questions \ref{kk} and \ref{jj}.

\begin{corollary}
Every Tychonoff feathered topological gyrogroup is paracompact.
\end{corollary}

\begin{corollary}
Every Tychonoff feathered topological gyrogroup is a $D$-space.
\end{corollary}

\end{document}